\documentclass[11pt,reqno]{amsart}
\usepackage{amssymb,mathrsfs,graphicx,subfigure, enumerate}
\usepackage{amsmath,amsfonts,amssymb,amscd,amsthm,bbm}
\usepackage{extpfeil}
\usepackage{graphicx,colortbl}
\usepackage{float}
\usepackage{epsfig}
\usepackage{caption}
\usepackage{hyperref}
\usepackage{bm}
\graphicspath{{Figure/}}
\allowdisplaybreaks
\usepackage{comment}
\usepackage[margin=1in]{geometry}

\makeatletter
\@namedef{subjclassname@2020}{\textup{2020} Mathematics Subject Classification}
\makeatother

\title[]{Quantitative Estimates for Traveling Wave Solutions of the Navier--Stokes--Cattaneo--Christov System}

\author[Kang]{Moon-Jin Kang}
\address[Moon-Jin Kang]{\newline Department of Mathematical Sciences \newline Korea Advanced Institute of Science and Technology, Daejeon  34141, Republic of Korea}
\email{moonjinkang@kaist.ac.kr}

\author[Kim]{Nayeon Kim}
\address[Nayeon Kim]{\newline Department of Mathematical Sciences \newline Korea Advanced Institute of Science and Technology, Daejeon  34141, Republic of Korea}
\email{ny2347@kaist.ac.kr}

\author[Oh]{HyeonSeop Oh}
\address[HyeonSeop Oh]{\newline Department of Mathematical Sciences \newline Korea Advanced Institute of Science and Technology, Daejeon  34141, Republic of Korea}
\email{ohs2509@kaist.ac.kr}

\date{\today}

\allowdisplaybreaks

\begin{document}
	\newtheorem{theorem}{Theorem}[section]
	\newtheorem{lemma}{Lemma}[section]
	\newtheorem{corollary}{Corollary}[section]
	\newtheorem{proposition}{Proposition}[section]
	\newtheorem{remark}{Remark}[section]
	\newtheorem{definition}{Definition}[section]
	
	\renewcommand{\theequation}{\thesection.\arabic{equation}}
	\renewcommand{\thetheorem}{\thesection.\arabic{theorem}}
	\renewcommand{\thelemma}{\thesection.\arabic{lemma}}
	\newcommand{\bbr}{\mathbb R}
	\newcommand{\bbz}{\mathbb Z}
	\newcommand{\bbn}{\mathbb N}
	\newcommand{\bbs}{\mathbb S}
	\newcommand{\bbp}{\mathbb P}
	\newcommand{\bbt}{\mathbb T}
    \newcommand{\cP}{\mathcal{P}}
	\newcommand{\<}{\langle}
	\renewcommand{\>}{\rangle}
	\newcommand{\e}{\varepsilon}
    \newcommand{\vt}{\vartheta}
	\newcommand{\pa}{\partial}
	\newcommand{\tU}{\widetilde{U}}
	\newcommand{\tu}{\tilde{u}}
	\newcommand{\tv}{\tilde{v}}
	\newcommand{\tw}{\tilde{w}}
	\newcommand{\tth}{\tilde{\theta}}
    \newcommand{\tq}{\tilde{q}}
    \newcommand{\tp}{\tilde{p}}
    \newcommand{\ds}{\delta_S}
    \newcommand{\dr}{\delta_R}
	
	\newcommand{\rd}{\partial}
	\newcommand{\na}{\nabla}
	
	\newcommand{\infi}{\infty}
	\newcommand{\R}{\mathbb{R}}	
	\newcommand{\sX}{\dot{X}}
	\newcommand{\bB}{\bold{B}}
	\newcommand{\bG}{\bold{G}}
	\newcommand{\bS}{\bold{S}}
	\newcommand{\bD}{\bold{D}}
	\newcommand{\bX}{\bold{X}}
	\newcommand{\bY}{\bold{Y}}
    \newcommand{\bJ}{\bold{J}}
    \newcommand{\bQ}{\bold{Q}}
	\newcommand{\cB}{\mathcal{B}}
	\newcommand{\cG}{\mathcal{G}}
	\newcommand{\cS}{\mathcal{S}}
	\newcommand{\cD}{\mathcal{D}}
    \newcommand{\cE}{\mathcal{E}}
    \newcommand{\tB}{\widetilde{\bold{B}}}
	
	
	\newcommand{\norm}[1]{\left\lVert#1\right\rVert}
	\newcommand{\beq}{\begin{equation}}
    \newcommand{\eeq}{\end{equation}}

    \newcommand{\eps}{\varepsilon }

    \numberwithin{equation}{section}
    \def \x {\xi}
    \def \th {\theta}
    \def \s {\sigma}

    \subjclass[2020]{35C07, 34E15, 76N06} 
	
	
	\thanks{\textbf{Acknowledgment.} This work was carried out at the Ulsan National Institute of Science and Technology (UNIST) in November 2025 and at Kobe University in April 2026. The authors are grateful to both institutions for their warm hospitality. M.-J. Kang, N. Kim and H. Oh were partially supported by the National Research Foundation of Korea (RS-2024-00361663). }
    
	\begin{abstract} 
        We study the one-dimensional Navier--Stokes--Cattaneo--Christov system, in which heat conduction is governed by the Cattaneo--Christov law, a hyperbolic relaxation of Fourier's law introduced to model finite-speed heat propagation. Using geometric singular perturbation theory, we establish the existence and uniqueness of monotone viscous shock profiles when the shock strength is sufficiently small. We further derive quantitative estimates for these profiles that are uniform with respect to the relaxation parameter. These uniform estimates play a crucial role in the companion paper \cite{KKOU26}, which analyzes the stability of viscous shock waves and justifies the relaxation limit to the Navier--Stokes--Fourier system.
	\end{abstract}
    
\maketitle

\tableofcontents
\section{Introduction}
\setcounter{equation}{0}
The one-dimensional motion of a compressible viscous, heat-conducting fluid can be described by the following system in Eulerian coordinates $(t,y)$:

\begin{equation}\label{eq:fluid}
\begin{cases}
        &\rho_t + (\rho u)_y = 0, \\
    &(\rho u)_t + (\rho u^2 + p(\rho,e))_y = (\mu u_y)_y, \\
    &(\rho E)_t + \big((\rho E + p(\rho,e)) u\big)_y + q_y =(\mu uu_y)_y, \\
\end{cases}
\end{equation}
where $\rho>0$ is the density, $u$ is the fluid velocity, $E:=e+\frac{u^2}{2}$ is the specific total energy, and $e$ is the specific internal
energy. $\mu>0$ denotes the viscosity coefficient, and $q$ denotes the heat
flux. We consider a polytropic ideal gas, that is, the pressure and the internal energy are given by
\begin{equation*}
    p=p(\rho,e)=(\gamma-1)\rho e
      =R\rho \theta,
    \qquad
    e=\frac{R}{\gamma-1}\theta,
\end{equation*}
where $\theta>0$ is the absolute temperature, $R>0$ is the gas constant, and $\gamma>1$ is the adiabatic constant.

In the classical theory of heat conduction, the heat flux is described by Fourier's law:
\begin{equation}\label{eq:F}
    q= - \kappa \theta_y,
\end{equation}
where $\kappa>0$ is the thermal conductivity. However, Fourier's law results in the so-called \textit{paradox of heat conduction}---thermal disturbances propagate at infinite speed (see, for example, \cite{Jo89}).

To address this limitation, Cattaneo \cite{C48} proposed a hyperbolic model for heat conduction by introducing a relaxation term into Fourier’s law known as the Maxwell-Cattaneo law:
\begin{equation}\label{eq:MC}
    \tau q_t + q + \kappa\theta_y = 0,
\end{equation}
where $\tau>0$ denotes the relaxation time of the heat flux. 
To illustrate how \eqref{eq:MC} leads to the finite speed of heat propagation, we substitute $u \equiv 0$ and $\rho \equiv 1$ into \eqref{eq:fluid}$_3$ and \eqref{eq:MC}. Combining these two equations, we obtain the following damped wave equation for the temperature:
\[
\frac{R}{\gamma-1}(\tau \theta_{tt} + \theta_t) - \kappa \theta_{yy}=0,
\]
with propagation speed $\sqrt{\kappa (\gamma-1)/(R\tau)}$.

However, the classical Maxwell--Cattaneo law is not Galilean invariant when applied to a moving medium. To address this issue, Christov and Jordan \cite{CJ05} proposed replacing $q_t$ in \eqref{eq:MC} with the material derivative of the heat flux.  In the multi-dimensional case, however, the resulting law is not invariant under time-dependent rotations of the reference frame. Christov \cite{C09} therefore proposed a frame-indifferent formulation using Oldroyd's upper-convected derivative of the heat flux. In one dimension, both formulations coincide and reduce to
\begin{equation}\label{eq:CC}
\tau(q_t+uq_y)+q+\kappa\theta_y=0.
\end{equation}
The system \eqref{eq:fluid}, together with \eqref{eq:CC}, is referred to as the Navier--Stokes--Cattaneo--Christov (NSCC) system.\\

In this paper, we consider the one-dimensional NSCC system in Lagrangian mass coordinates $(t,x)$:
\begin{equation}\label{eq:tx_sys}
\begin{cases}
    &v_t - u_x = 0, \\
    &u_t + p(v,\th)_x = \left(\mu \frac{u_x}{v}\right)_x, \\
    &E_t + (p(v,\th) u)_x + q_x = \left(\mu \frac{uu_x}{v}\right)_x, \\
    &\tau q_t + q + \kappa \frac{\theta_x}{v} = 0,
\end{cases}
\end{equation}
where $v:=1/\rho$ is the specific volume, and the pressure is defined by
\[
    p=p(v,\theta):=\frac{R\theta}{v}.
\]

The main objective of this paper is to establish the existence of viscous shock waves $(v^S,u^S,\th^S,q^S)(\xi) = (v^S,u^S,\th^S,q^S)(x-\sigma t)$, that is, traveling wave solutions to the NSCC system connecting the two far-field states $(v_-,u_-,\th_-,0)$ and $(v_+,u_+,\th_+,0)$, and satisfying the following ODE system:
\begin{equation}\label{eq:vs}
\begin{cases}
    & - \sigma (v^S)' - (u^S)' = 0, \hspace{2cm} ' = \frac{d}{d\xi}, \\
    & - \sigma (u^S)' + (p(v^S,\theta^S))' = \left(\mu \frac{(u^S)'}{v^S}\right)', \\
    & -\sigma(E^S)' + \left(p(v^S,\theta^S) u^S + q^S\right)' = \left(\mu \frac{u^S(u^S)'}{v^S}\right)', \\
    & -\tau \sigma (q^S)' + q^S + \frac{\kappa}{v^S} (\theta^S)' = 0,\\
    &\lim\limits_{\xi\to-\infty}(v^S,u^S,\theta^S,q^S)(\xi) = (v_-,u_-,\theta_-,0), \quad
\lim\limits_{\xi\to+\infty}(v^S,u^S,\theta^S,q^S)(\xi) = (v_+,u_+,\theta_+,0),
\end{cases}
\end{equation}
where the shock strength is sufficiently small. Here, $
E^S := \frac{R}{\gamma-1}\theta^S + \frac{(u^S)^2}{2}$. The shock speed $\sigma$ is determined by the Rankine--Hugoniot condition and the Lax entropy condition:
\begin{equation}\label{eq:RH_cond}
\begin{aligned}
    &\exists \, \sigma \, \, \text{s.t. } \begin{cases}
        &-\sigma(v-v_-) - (u-u_-) = 0, \\
        &-\sigma(u-u_-)+(p(v,\theta)-p(v_-,\theta_-)) = 0, \\
        &-\sigma(E-E_-) + (p(v,\theta)u-p(v_-,\theta_-)u_-) = 0,
    \end{cases}\\
    &\text{and either } \lambda_1(v_-,\th_-) > \sigma > \lambda_1(v_+,\th_+) \, \, \text{or }  \lambda_3(v_-,\th_-) > \sigma > \lambda_3(v_+,\th_+) \, \, \text{holds.}
\end{aligned}
\end{equation}
Here, $E_- := \frac{R}{\gamma-1}\th_- + \frac{u_-^2}{2}$ and $\lambda_1$ and $\lambda_3$ are the first and third characteristic speeds of the Euler system in Lagrangian mass coordinates:
\[
\lambda_1(v,\th) = -\sqrt{\frac{\gamma p(v,\theta)}{v}}
= - \frac{\sqrt{\gamma R\theta}}{v}, \quad \lambda_3 (v,\th) = \frac{\sqrt{\gamma R\theta}}{v}.
\]
For $k =1,3$, $(v^S,u^S,\th^S,q^S)$ is a viscous $k$-shock wave if its speed $\sigma$ satisfies
\[
\lambda_k(v_-,\th_-) > \sigma > \lambda_k(v_+,\th_+).
\]
It follows from \eqref{eq:RH_cond} that the shock speed $\sigma$ is given by 
\[
\sigma = -\sqrt{-\frac{p(v_+,\theta_+)-p(v_-,\theta_-)}{v_+-v_-}} \,\, \text{for a 1-shock}, \quad \sigma = \sqrt{-\frac{p(v_+,\theta_+)-p(v_-,\theta_-)}{v_+-v_-}} \,\, \text{for a 3-shock}.
\]

\subsection{Main Results}
We now state the main results of this paper. Throughout the remainder of the paper, we use the notation
\[
U:=(v,u,\theta,q),
\]
with the same convention for superscripts and subscripts, for example,
$U^S=(v^S,u^S,\theta^S,q^S)$. In particular,
\[
U_-:=(v_-,u_-,\theta_-,0),\qquad
U_+:=(v_+,u_+,\theta_+,0).
\]

Our main theorem shows that the NSCC system \eqref{eq:tx_sys} admits a viscous shock profile $U^S$ when the shock strength is sufficiently small. We also derive quantitative estimates for $U^S$. We emphasize that, for a fixed shock strength, the results of Theorem~\ref{thm:ex} below hold uniformly with respect to the relaxation parameter $\tau$.\\

This work is motivated by the companion paper \cite{KKOU26}, which studies the time-asymptotic stability of composite waves consisting of a rarefaction wave and a viscous shock wave for the NSCC system. \cite{KKOU26} also justifies the relaxation limit from the NSCC system to the Navier--Stokes--Fourier system (\eqref{eq:fluid} with \eqref{eq:F}), as $\tau \to 0+$. The quantitative estimates for the viscous shock profile $U^S$ established in Theorem~\ref{thm:ex} play an important role in the stability analysis (see also \cite{EEK26,KV21,KVW23,KVW-NSF}). Since $U^S$ depends on $\tau$, the uniformity of these estimates in $\tau$ is crucial to the compactness argument for the relaxation limit.

\begin{theorem}\label{thm:ex}
For any constant state $U_-=(v_-,u_-,\th_-,0)$ with $v_->0$ and $\theta_->0$, there exists a constant $M_{-}>0$ depending on $U_-$ such that the following holds.

There exist positive constants $\delta$, $C$, $C_1$, and $C_2$ such that, for any $0<\tau < M_-$ and right-end state $U_+=(v_+,u_+,\th_+,0)$ satisfying \eqref{eq:RH_cond} and $0<|v_- - v_+|:=\delta_S<\delta$, there exists a viscous shock wave $U^S(\xi) = U^S(x-\sigma t)$ for the NSCC system \eqref{eq:tx_sys} connecting $U_-$ to $U_+$. 

In the 1-shock case, we have
\begin{equation}\label{est:vsmon1}
    (v^S)'<0, \quad (u^S)'<0, \quad (\th^S)'>0, \quad \forall \x \in \mathbb{R},
\end{equation}
and
\begin{equation*}
    q^S <0, \quad \forall \x \in \mathbb{R}.
\end{equation*}
In the 3-shock case, we have
\begin{equation}\label{est:vsmon}
    (v^S)'>0, \quad (u^S)'<0, \quad (\th^S)'<0, \quad \forall \x \in \mathbb{R},
\end{equation}
and
\begin{equation}\label{est:qptv0}
    q^S >0, \quad \forall \x \in \mathbb{R}.
\end{equation}
Moreover, the viscous shock profile $U^S$ is unique up to translation among profiles satisfying the corresponding monotonicity condition, that is, \eqref{est:vsmon1} for a 1-shock and \eqref{est:vsmon} for a 3-shock. 

Let $A$ be the constant defined by 
\[
A = \frac{R\gamma}{\kappa (\gamma-1)^2 + R\gamma \mu}\frac{\sigma_-(\gamma+1)}{2},
\]
where $p_- := \frac{R\th_-}{v_-}$, and
\[
\sigma_- := -\sqrt{\frac{\gamma p_-}{v_-}} = -\frac{\sqrt{\gamma R \theta_-}}{v_-} \, \, \text{for a 1-shock,} \quad \sigma_- := \sqrt{\frac{\gamma p_-}{v_-}} = \frac{\sqrt{\gamma R \theta_-}}{v_-} \, \, \text{for a 3-shock},
\]
which satisfies
\[
|\sigma - \sigma_-| \leq C\delta_S.
\]
Then, the following estimates hold:
\begin{equation}\label{est:Jac}
    |(v^S)' - A(v_+ - v^S)(v^S-v_-)| \leq C\delta_S (v_+ - v^S)(v^S-v_-), \quad \forall \x \in \mathbb{R}. 
\end{equation}
As a consequence, for the viscous shock profile satisfying $v^S(0)=(v_-+v_+)/2$, we obtain the following quantitative estimates:
\begin{equation}\label{est:vsexp}
\begin{aligned}
&C^{-1}\delta_S e^{-C_2\delta_S |\x|} \leq |(v^S - v_+,u^S - u_+,\th^S - \th_+)| \leq C\delta_S e^{-C_1\delta_S |\x|}, \quad \forall \x>0, \\
&C^{-1}\delta_S e^{-C_2\delta_S |\x|} \leq |(v^S - v_-,u^S - u_-,\th^S - \th_-)| \leq C\delta_S e^{-C_1\delta_S |\x|}, \quad \forall \x<0,\\
&C^{-1}\delta_S^2 e^{-C_2\delta_S |\x|} \leq |((v^S)',(u^S)',(\th^S)')| \leq C\delta_S^2 e^{-C_1\delta_S |\x|}, \quad \forall \x \in \mathbb{R}. 
\end{aligned}
\end{equation}
In addition, we have $|(v^S)'| \sim |(u^S)'| \sim |(\th^S)'|$, and 
\begin{equation}\label{est:vshigh}
\begin{aligned}
\left|q^S\right| &\leq C\big|((v^S)', (u^S)', (\theta^S)')\big|,\\
\left|(q^S)'\right| + \left|\left((v^S)^{(n)}, (u^S)^{(n)}, (\theta^S)^{(n)}, (q^S)^{(n)} \right)\right|&\leq C\delta_S \big|((v^S)', (u^S)', (\theta^S)')\big|, \quad n=2,3.
\end{aligned}
\end{equation}
Furthermore, the following estimates hold:
\begin{equation}\label{est:ratio}
\begin{aligned}
\left|(u^S)' + \sigma_- (v^S)' \right| &\leq C\delta_S |(v^S)'|, \quad \xi \in \mathbb{R},\\
\left|(\theta^S)' + \frac{(\gamma-1)p_-}{R}(v^S)' \right| &\leq C\delta_S |(v^S)'|, \quad \xi \in \mathbb{R}.
\end{aligned}
\end{equation}
\end{theorem}
\begin{remark}
    In Theorem~\ref{thm:ex}, we establish the existence and quantitative properties of a family of traveling wave solutions to the NSCC system for $0<\tau<M_-$ connecting $U_-$ to $U_+$. The constants $\delta$, $C$, $C_1$, and $C_2$ in the theorem are independent of $\tau$. 
\end{remark}
\begin{remark}\label{rmk:1shock}
    In what follows, without loss of generality, we consider only the viscous 3-shock case. The corresponding existence result and quantitative estimates for viscous 1-shock profiles follow by the transformation $x \to -x$, $u \to -u$, $q \to -q$, and $\sigma \to -\sigma$, with the left and right end states interchanged.
\end{remark}
\subsection{Idea of Proof}
First, to illustrate the necessity of a bound for the relaxation parameter $\tau$ and to see how uniform estimates in $\tau$ can be obtained, we consider the Burgers equation with a Cattaneo--Christov law for the diffusive flux as a toy model:
\begin{equation*}
  \begin{cases}
    &u_t + uu_x + q_x = 0,\\
    &\tau(q_t + uq_x) + q + u_x = 0.
\end{cases}  
\end{equation*}
For simplicity, we consider a stationary shock $(u^S,q^S)$ connecting $(u_-,0)$ to $(u_+,0)$ and satisfying
\beq\label{eq:BCCS}
\begin{cases}
    &u^S(u^S)' + (q^S)' = 0, \quad ' = \frac{d}{dx},\\
    &\tau u^S (q^S)' + q^S + (u^S)' = 0,\\
    &\lim\limits_{x \to -\infty}(u^S,q^S) = (u_-,0), \quad \lim\limits_{x \to +\infty}(u^S,q^S) = (-u_-,0)=:(u_+,0),
\end{cases}
\eeq
where $u_->0$ and $u_+ = -u_-$. Integrating \eqref{eq:BCCS}$_1$ from $-\infty$ to $x$ gives
\[
q^S = \frac{1}{2}(u_-^2 - (u^S)^2).
\]
Substituting this identity and \eqref{eq:BCCS}$_1$ into \eqref{eq:BCCS}$_2$, we obtain
\begin{equation}\label{eq:twBC}
    (1-\tau (u^S)^2)(u^S)' = \frac{1}{2}(u^S - u_-)(u^S - u_+).
\end{equation}
For $\tau < \frac{1}{(u_-)^2}$, the coefficient of $(u^S)'$ in \eqref{eq:twBC} is strictly positive on $[u_+,u_-]$. 
Since the right-hand side is negative for $u^S\in(u_+,u_-)$, \eqref{eq:twBC} admits a strictly decreasing shock profile connecting $u_-$ to $u_+$.

Now, fix $c>0$ and let $\delta_S := u_- - u_+$ denote the shock strength. For each fixed sufficiently small $\delta_S$ satisfying $c (u_-)^2 < 1$, the coefficient $1-\tau(u^S)^2$ in \eqref{eq:twBC} has a uniform positive lower bound for any $0 < \tau \leq c$ (note that $c$ corresponds to the constant $M_-$ in Theorem~\ref{thm:ex}, as defined in \eqref{def:Mmin}). It follows from \eqref{eq:twBC} that, for any $0<\tau \leq c$, we have 
\begin{equation}\label{eq:BEdec}
(u^S)' = \left(\frac{1}{2} + O(\tau \delta_S^2)\right)(u^S - u_-)(u^S - u_+),
\end{equation}
where the implicit constant is independent of $\tau$. 
From this expansion, we can derive quantitative estimates for the viscous shock waves of the Burgers equation analogous to those in Theorem~\ref{thm:ex}. For related results on the existence and properties of viscous shocks in scalar conservation laws and the isentropic Navier--Stokes system with Cattaneo-type relaxation, see \cite{NK18,GH26ss,GH26sr}.\\

We now turn to the NSCC system. Our proof uses geometric singular perturbation theory as developed by Fenichel \cite{F71, F79}. This theory has been widely used to construct heteroclinic and homoclinic orbits in various systems (see, for example, \cite{J84,MT26,O94}). In this paper, as in \cite{FPZ23}, we introduce a spatial rescaling based on the shock strength, thereby transforming the equations \eqref{eq:vs} for the traveling wave solution into a slow-fast system with the shock strength as a small parameter. For related applications of this approach to the construction of traveling waves, see \cite{EE26, EEKO25} for Brenner--Navier--Stokes--Fourier systems, \cite{FLP26, FPZ23, HKK25} for Navier--Stokes--Korteweg systems, and \cite{H26} for the Navier--Stokes--Fourier--Korteweg system. 

Applying this approach to the NSCC system requires an additional step because, for each fixed, sufficiently small shock strength, we aim to construct a viscous shock profile for every $0<\tau<M_-$. To handle all such $\tau$ simultaneously, we introduce $\tau$ as an additional dynamical variable by augmenting the rescaled equations with $\tau'=0$, as in \eqref{sys_new}. By Fenichel's theorem (Proposition~\ref{prop:Fen}), we construct a locally invariant manifold as a perturbation of the critical manifold. On each slice of the manifold with $\tau$ fixed, we construct a heteroclinic orbit joining two equilibria. In the original variables, these orbits give the desired family of viscous shock profiles connecting $U_-$ to $U_+$.

The Burgers example also suggests why the quantitative estimates for viscous shock profiles of the NSCC system can be made uniform in $\tau$. The critical manifold \eqref{def:CM} of \eqref{sys_new} is determined by $f(\tau,w_0,w_1,0)=0$, with $f$ defined in \eqref{def:f}. By \eqref{id:fcrit}, it is given by 
\[
w_1 = Aw_0(1-w_0),
\]
where the constant $A$ is independent of $\tau$. Thus, as in the Burgers example, the graph of the locally invariant manifold depends on $\tau$ only through the higher-order terms in the shock strength. Bounding these higher-order terms uniformly in $\tau$, we obtain the estimates \eqref{eq:vsreduct} for $U^S$ (see \eqref{est:v'bd}), which have a similar structure to the estimates \eqref{eq:BEdec} in the Burgers case.\\

The paper is organized as follows. In Section~\ref{sec:FGSPT}, we recall the geometric singular perturbation theory developed by Fenichel. In Section~\ref{sec:ex}, we establish the existence and uniqueness of viscous shock waves by analyzing the slow-fast system \eqref{sys_new} derived from the equations of traveling wave solutions \eqref{eq:vs}. In Section~\ref{sec:qe}, we derive quantitative estimates for viscous shock waves and complete the proof of Theorem~\ref{thm:ex}.

\section{Fenichel's Geometric Singular Perturbation Theory}
\label{sec:FGSPT}
In this section, we briefly review the geometric singular perturbation theory developed by Fenichel \cite{F71,F79}. For further details, we refer to \cite{F71,F79,Jones}.

We consider the system of ODEs with a (small) parameter $\e$
\begin{equation}\label{slow}
\begin{aligned}
\begin{cases}
    &\e x' = f(x,y,\e),\\
    &y' = g(x,y,\e),  
\end{cases}
\end{aligned}
\end{equation}
where $x \in \mathbb{R}^n, y \in \mathbb{R}^m$, and $f,g \in C^\infty(U\times I)$, with $U \subset \mathbb{R}^{n+m}$ open and $I$ an open interval containing $0$. We say that an $m$-dimensional manifold $\mathcal M_0\subset U\subset\mathbb R^{n+m}$ is a \textit{critical manifold} of the system \eqref{slow} if $f(x,y,0) = 0$ for every $(x,y)\in \mathcal{M}_0$.

\begin{definition}
We say that the critical manifold $\mathcal{M}_0$ is normally hyperbolic with respect to the associated fast system if the $n \times n$ matrix
\[
    D_xf(x,y,0)
\]
has $n$ eigenvalues (counting multiplicity) with nonzero real part for each $(x,y) \in \mathcal{M}_0$.
\end{definition}

\begin{definition}
For a fixed $\e\ne0$, a set $\mathcal{M} \subseteq \mathbb{R}^{n+m}$ is locally invariant under the flow of \eqref{slow} if there is an open neighborhood \(V\subset U\) of \(\mathcal M\) such that for any $(x_0,y_0) \in \mathcal{M}$ and any $T \in \mathbb{R}$, the trajectory $(x,y)$ starting at $(x_0,y_0)$ with $(x,y)([0,T]) \subset V$ satisfies $(x,y)([0,T]) \subset \mathcal{M}$ (when $T<0$, replace $[0,T]$ with $[T,0]$).
\end{definition}
We now state the graphical version of Fenichel’s first theorem.
\begin{proposition}[\cite{Jones}]\label{prop:Fen}
    Consider the system \eqref{slow} with a normally hyperbolic critical manifold $\mathcal{M}_0$. Fix a compact, simply connected domain $K \subset \mathbb{R}^m$ with smooth boundary, and suppose that there exists a smooth function $h:K \to \mathbb{R}^n$ such that 
    \[
    \{(x,y)\,|\,x=h(y), \, \, y \in K\} \subset \mathcal{M}_0.
    \]
    Then, for every fixed $r>0$, there exists $\e_0>0$ such that for any $\e$ with $|\e|<\e_0$, there is a function $h^\e:K \to \mathbb{R}^n$ such that, for each $\e\ne0$, the graph of $h^\e$ 
    \[
    \{(x,y) \, | \, x = h^{\e}(y), \, \, y \in K\}
    \] 
    is contained in an $m$-dimensional manifold $\mathcal{M}_\e$ which is locally invariant under \eqref{slow}. Moreover, $h^\e$ is $C^r$, jointly in $\e$ and $y$ and $h = h^0$ on $K$.
\end{proposition}

Throughout this paper, we refer to the graph of $h^\e$ in Proposition~\ref{prop:Fen} as a \textit{locally invariant graph}.\\

Fix an integer $r \geq 1$. By Proposition~\ref{prop:Fen} and Taylor's theorem, there exists a function $s=s(y,\e)$, which is jointly $C^r$ in $y$ and $\e$ such that
\[
h^\e(y) = h(y) + \e s(y,\e),
\] 
for all $y \in K$ and $|\e| < \e_0$.

\section{Proof of Theorem~\ref{thm:ex}: Existence and Uniqueness}\label{sec:ex}
\setcounter{equation}{0}
In this section, we prove the existence and uniqueness of traveling wave solutions to the NSCC system \eqref{eq:tx_sys}. Recall that the traveling wave solution $(v^S,u^S,\th^S,q^S)(\xi) = (v^S,u^S,\th^S,q^S)(x-\sigma t)$ connecting $U_-$ to $U_+$ satisfies the ODE system \eqref{eq:vs},
where the traveling wave speed $\sigma$ is determined by the Rankine--Hugoniot condition and the Lax entropy condition \eqref{eq:RH_cond}. As mentioned in Remark~\ref{rmk:1shock}, we consider only the 3-shock case throughout this paper. 
By \cite[(3.17)]{EEKO25}, the 3-shock speed can be written explicitly as
\begin{equation}\label{eq:RH2}
    \sigma = \sqrt{\frac{\gamma p_-}{v_- + \frac{\gamma+1}{2}(v_+ - v_-)}}.
\end{equation}
For simplicity, we introduce the following shorthand notation for the pressure terms: 
        \[
        p := p(v,\theta), \quad p^S := p(v^S,\theta^S),\quad \text{and} \quad p_- := p(v_-,\theta_-). 
        \]
Integrating \eqref{eq:vs}$_1$-\eqref{eq:vs}$_3$ over $(-\infty,\xi]$ 
yields
\begin{equation}\label{eq:vs_int}
\begin{cases}
    & - \sigma (v^S-v_-) - (u^S-u_-) = 0, \\
    & - \sigma (u^S-u_-) + (p^S-p_-) = \mu \frac{(u^S)'}{v^S}, \\
    & -\frac{R\sigma}{\gamma-1}(\theta^S-\theta_-) + p_-\left(u^S-u_-\right)+\frac{\sigma}{2}(u^S-u_-)^2+q^S = 0, \\
    & -\tau \sigma (q^S)' + q^S + \frac{\kappa}{v^S} (\theta^S)' = 0,
\end{cases}
\end{equation}
Using $\eqref{eq:vs}_1$ and $\eqref{eq:vs_int}_1$, we eliminate $u^S$ from the second and third equations of \eqref{eq:vs_int} to obtain
\begin{equation}\label{tw:iNSCC}
\begin{aligned}
\begin{cases}
    &\sigma^2 (v^S - v_-) + (p^S - p_-) = -\mu \sigma \frac{(v^S)'}{v^S},\\
    &\sigma \left(\frac{R}{\gamma -1}(\th^S - \th_-) - \frac{\sigma^2}{2}(v^S - v_-)^2 \right) + \sigma p_- (v^S - v_-) = q^S,\\
    &-\sigma \tau (q^S)' + q^S + \frac{\kappa}{v^S} (\theta^S)' = 0.
\end{cases}    
\end{aligned}
\end{equation}
From \eqref{tw:iNSCC}$_1$, we deduce that 
\begin{equation}\label{id:thS}
(\th^S) = \frac{v^S}{R}(p_- - \sigma^2(v^S - v_-)) - \frac{\mu \sigma}{R}(v^S)', \quad \text{and} \quad (\th^S)' = \frac{1}{R}(p_- - 2\sigma^2v^S + \sigma^2 v_-)(v^S)' - \frac{\mu \sigma}{R}(v^S)''.
\end{equation}
Moreover, substituting \eqref{tw:iNSCC}$_2$ into \eqref{tw:iNSCC}$_3$, we obtain
\begin{equation}\label{id:qS}
\begin{aligned}
   q^S &= \tau \sigma (q^S)' - \frac{\kappa}{v^S}(\th^S)'\\
   &= \tau \sigma \left(\frac{R\sigma}{\gamma -1}(\th^S)' + \sigma\big(-\sigma^2(v^S - v_-) + p_- \big)(v^S)' \right) - \frac{\kappa}{v^S}(\th^S)'\\
   &= \left(\frac{\tau \sigma^2 R}{\gamma -1} - \frac{\kappa}{v^S} \right)(\th^S)' + \tau \sigma^2\big(p_- - \sigma^2 (v^S - v_-)\big)(v^S)'.
\end{aligned}
\end{equation}

Substituting \eqref{id:thS} and \eqref{id:qS} into \eqref{tw:iNSCC}$_2$, we obtain the following second-order ODE for $v^S$:
\begin{equation}\label{ode_new}
  \begin{aligned}
    &\left[\frac{\kappa \mu \sigma}{Rv^S} - \frac{\mu \tau \sigma^3}{\gamma -1} \right](v^S)'' \\
    &= \left(-\frac{\sigma^3}{\gamma -1}v^S(v^S - v_-) - \frac{\sigma^3}{2}(v^S - v_-)^2 + \frac{\gamma \sigma p_-}{\gamma -1}(v^S -v_-) \right)\\
    &+\left(\frac{\kappa}{R v^S}(p_- - 2\sigma^2 v^S + \sigma^2 v_-) - \frac{\mu \sigma^2}{\gamma -1} +\frac{\tau \sigma^2}{\gamma-1}\big(-\gamma p_- + (\gamma+1)\sigma^2 v^S - \gamma \sigma^2 v_- \big) 
    \right)(v^S)'.
\end{aligned}  
\end{equation}

To establish the existence of the viscous shock profile $v^S$, we will apply Fenichel's theorem (Proposition~\ref{prop:Fen}) to the slow-fast system \eqref{sys_new} for the rescaled variables $w_0$ and $w_1$, with $\tau$ as an additional variable. A solution $v^S$ of the second-order ODE \eqref{ode_new} can then be recovered from a solution of \eqref{sys_new} by \eqref{def:vS}.


\subsection{Proof of Theorem~\ref{thm:ex}: Existence}
For a fixed, sufficiently small parameter $\e \in \mathbb{R}$, consider the following system of ODEs:
\begin{equation}\label{sys_new}
    \begin{cases}
    &\tau'(z) = 0,\\
    &w_0'(z) = w_1(z),\\
    &\e w_1'(z) = f(\tau(z),w_0(z),w_1(z),\e),
\end{cases}
\end{equation}
where 
\begin{equation}\label{def:f}
\begin{aligned}
    &f(\tau(z),w_0(z),w_1(z),\e)\\
    &:= \frac{1}{\e}\left[\frac{\kappa \mu \sigma_\e}{R(\e w_0 + v_-)} - \frac{\mu \tau \sigma_\e^3}{\gamma -1} \right]^{-1}\underbrace{\left(-\frac{\sigma_\e^3}{\gamma-1}(\e w_0 + v_-) w_0 - \frac{\sigma_\e^3}{2}\e w_0^2 + \frac{\gamma \sigma_\e p_-}{\gamma -1}w_0\right)}_{=:\mathcal{I}(\e)}\\
    &+\left[\frac{\kappa \mu \sigma_\e}{R(\e w_0 + v_-)} - \frac{\mu \tau \sigma_\e^3}{\gamma -1} \right]^{-1}\left(\frac{\kappa}{R(\e w_0 + v_-)}(p_- - 2\sigma_\e^2 (\e w_0 + v_-) + \sigma_\e^2 v_-) - \frac{\mu \sigma_\e^2}{\gamma-1} \right)w_1\\
    &+\left[\frac{\kappa \mu \sigma_\e}{R(\e w_0 + v_-)} - \frac{\mu \tau \sigma_\e^3}{\gamma -1} \right]^{-1}\frac{\tau \sigma_\e^2}{\gamma-1}\big(-\gamma p_- + (\gamma+1)\sigma_\e^2(\e w_0 + v_-) - \gamma \sigma_\e^2 v_-)w_1,
\end{aligned}
\end{equation}
and
\begin{equation}\label{def:se}
  \sigma_\e := \frac{\sqrt{\gamma p_-}}{\sqrt{v_- + \frac{\gamma +1}{2}\e}}.  
\end{equation}
Indeed, the function $f(\tau,w_0,w_1,\e)$ is smooth for $\e$ in a neighborhood of $0$. In fact, by \eqref{def:se},
\begin{equation}\label{est:Ie}
\begin{aligned}
\frac{1}{\e}\mathcal{I}(\e) &= -\sigma_\e^3\left(\frac{1}{\gamma-1} + \frac{1}{2}\right) w_0^2 + \frac{1}{\e}\frac{\s_\e}{\gamma-1}(- \s_\e^2 v_- + \gamma p_-)w_0\\
&= -\s_\e^3\left(\frac{1}{\gamma-1} + \frac{1}{2}\right)\left(w_0^2 -w_0\right),
\end{aligned}    
\end{equation}
which is smooth with respect to $\e$ near $\e=0$.

We now specify a domain in the $(\tau,w_0,w_1,\e)$-space on which $f(\tau,w_0,w_1,\e)$ is smooth. To this end, fix $M_->0$ such that
\begin{equation}\label{def:Mmin}
M_-<\frac{(\gamma-1)\kappa}{R\sigma_-^2v_-}.
\end{equation}
This implies that there exists $\eta>0$ sufficiently small such that
\[
\left[\frac{\kappa \mu \sigma_-}{Rv_-} - \frac{\mu \tau \sigma_-^3}{\gamma -1} \right] >0, \quad \forall \, \tau \in [-\eta, M_- + \eta].
\]
Next, choose $\e_1>0$ sufficiently small so that both quantities in the denominators of \eqref{def:f} are strictly positive, i.e.,
\begin{equation}\label{est:qptv}
\left[\frac{\kappa \mu \sigma_\e}{R(\e w_0 + v_-)} - \frac{\mu \tau \sigma_\e^3}{\gamma -1} \right]>0, \,\, \text{and } \e w_0 + v_- > 0, \quad \forall \, (\tau,w_0,\e) \in [-\eta,M_- + \eta] \times [-1,2] \times [-\e_1,\e_1].
\end{equation}
Here, the interval $[-1,2]$ is chosen so that its interior contains the entire interval $[0,1]$, which is the closure of the range of $w_0$ along the heteroclinic orbits we aim to construct.

Define an open set $U$ in the $(\tau,w_0,w_1)$-space by 
\[
U := (-\eta, M_- + \eta) \times (-1,2) \times \mathbb{R}.
\]
It follows that the function $f(\tau,w_0,w_1,\e)$ defined in \eqref{def:f} is smooth on $U \times (-\e_1,\e_1)$.

Next, observe from \eqref{est:Ie} that, for every $\e \neq 0$, the set of critical points of \eqref{sys_new} with $\tau\in[0,M_-]$ is given by
\begin{equation*}
\{(a,0,0),(a,1,0):a\in [0,M_-] \}.
\end{equation*}

We now compute the critical manifold of the system \eqref{sys_new} and investigate its normal hyperbolicity. To this end, we first choose a compact, simply connected set $K$ with smooth boundary in the $(\tau,w_0)$-space such that 
\[
[0,M_-] \times [0,1] \subset \text{int}K, \quad K \subset \pi_{(\tau,w_0)} U,
\]
where $\pi_{(\tau,w_0)}$ denotes the projection onto the $(\tau,w_0)$-space.

Observe from \eqref{est:Ie} that
\begin{equation}\label{id:fcrit}
 \begin{aligned}
    f(\tau,w_0,w_1,0) &= -\left[\frac{\kappa \mu \sigma_-}{Rv_-} - \frac{\mu \tau \sigma_-^3}{\gamma -1} \right]^{-1}\s_-^3 \left(\frac{1}{\gamma-1} + \frac{1}{2} \right)(w_0^2 - w_0)\\
    &\quad+\left[\frac{\kappa \mu \sigma_-}{Rv_-} - \frac{\mu \tau \sigma_-^3}{\gamma -1} \right]^{-1}\left(\frac{\kappa}{Rv_-}(p_- - \s_-^2v_-) - \frac{\mu \s_-^2}{\gamma-1} \right)w_1\\
    &\quad +\left[\frac{\kappa \mu \sigma_-}{Rv_-} - \frac{\mu \tau \sigma_-^3}{\gamma -1} \right]^{-1}\frac{\tau \s_-^2}{\gamma-1}(-\gamma p_- + \s_-^2 v_-)w_1.
\end{aligned}   
\end{equation}
Since $\s_-^2 = \gamma p_-/v_-$, the last term in the above expression vanishes. Therefore, the critical manifold $\mathcal{M}_0$ associated with \eqref{sys_new} is given by
\begin{equation}\label{def:CM}
\begin{aligned}
    \mathcal{M}_0 &= \{(\tau,w_0,w_1) \in U\,|\, f(\tau,w_0,w_1,0)=0, \, \, (\tau,w_0) \in K\} \\
    &= \{(\tau,w_0,w_1) \in U\,|\, w_1 = Aw_0(1-w_0), \, \, (\tau,w_0) \in K\},
\end{aligned}
\end{equation}
where 
\[
A = \frac{R\gamma}{\kappa (\gamma-1)^2 + R\gamma \mu}\frac{\sigma_-(\gamma+1)}{2}.
\]
To verify the normal hyperbolicity, it suffices to show that
\begin{equation*}
    f_{w_1}(\tau,w_0,w_1,\e)\Big|_{\e =0} \neq 0.
\end{equation*}
A direct computation gives 
\begin{equation*}
\begin{aligned}
f_{w_1}(\tau,w_0,w_1,\e)\Big|_{\e =0} = \left[\frac{\kappa \mu \sigma_-}{Rv_-} - \frac{\mu \tau \sigma_-^3}{\gamma -1} \right]^{-1}\left(-\frac{\kappa(\gamma-1)\s_-^2}{R\gamma} - \frac{\mu \s_-^2}{\gamma-1} \right) <0,
\end{aligned}
\end{equation*}
provided that $\frac{\kappa \mu \sigma_-}{Rv_-} - \frac{\mu \tau \sigma_-^3}{\gamma -1}>0$, i.e., $\tau < \frac{(\gamma-1)\kappa}{R \s_-^2 v_-}$. Consequently, $\mathcal{M}_0$ is normally hyperbolic.

By Proposition~\ref{prop:Fen}, for any fixed integer $r\geq1$, there exist $\e_0 \in (0,\e_1)$, a family of locally invariant manifolds $\{\mathcal{M}_\e\}_{0<\e<\e_0}$, and a function $s_1(\tau,w_0,\e)$ of class $C^r$ jointly in $(\tau,w_0,\e)$, such that
\[
\{(\tau,w_0,w_1)\,|\, (\tau,w_0) \in K, \, \, w_1 = A w_0(1-w_0) + \e s_1(\tau,w_0,\e)\} \subset \mathcal{M}_\e.
\]

Denote
\[ \mathcal{F}(\tau,w_0,\e):=Aw_0(1-w_0)+\e s_1(\tau,w_0,\e). \]
On the locally invariant graph $w_1=\mathcal{F}(\tau,w_0,\e)$, the system \eqref{sys_new} reduces to
\beq\label{eq:w0inv}
\tau'=0,\qquad w_0'=\mathcal{F}(\tau,w_0,\e).
\eeq
Fix any $\tau_1\in[0,M_-]$. Since $\tau$ is constant along
each trajectory, the system \eqref{eq:w0inv} further reduces on the slice $\tau = \tau_1$
to the scalar ODE
\[
\tau = \tau_1,\qquad w_0'=\mathcal{F}(\tau_1,w_0,\e).
\]
Observe that there exists $\e_0>0$, depending on $M_-$, such that $Aw_0(1-w_0) + \e s_1(\tau_1,w_0,\e) > 0$ at $w_0= 1/2$ for all $\tau_1 \in [0,M_-]$ and $0<\e<\e_0$. By the same argument as in \cite[Section 3.1]{EEKO25}, we deduce that the system \eqref{sys_new} admits a family of heteroclinic orbits connecting $(\tau_1,0,0)$ to $(\tau_1,1,0)$ for each $\tau_1 \in[0,M_-]$. In particular, we have $w_0'>0$. We also emphasize that these critical points are on the locally invariant graph, so that
\[
s_1(\tau,0,\e) = s_1(\tau,1,\e) = 0, \quad \forall \tau \in [0,M_-], \,0<\e<\e_0.
\]
We now define $\e := v_+ - v_- = \delta_S>0$, and return to the original variables by defining
\begin{equation}\label{def:vS}
    v^S(\xi) - v_- := \e w_0(z), \quad z = \e \xi.
\end{equation}
Then, we find that $\s_\e = \s$, $(v^S)'(\xi) = \e^2 w_0'(z)$, $(v^S)''(\xi) = \e^3 w_0''(z)$, and \eqref{sys_new}$_3$ reduces to \eqref{ode_new}. Therefore, $v^S$ defined in \eqref{def:vS} is the desired monotone solution connecting $v_-$ to $v_+$. Finally, we define $u^S,\th^S$, and $q^S$ by
\begin{equation}\label{eq:vsint}
\begin{aligned}
    u^S &:= u_- - \s (v^S-v_-), \\
    \th^S &:= \frac{v^S}{R}(p_- - \s^2(v^S -v_-)) - \frac{\mu \s}{R}(v^S)',\\
    q^S &:= \left(\frac{\tau \sigma^2 R}{\gamma -1} - \frac{\kappa}{v^S} \right)(\th^S)' + \tau \sigma^2\big(p_-  - \sigma^2 (v^S - v_-)\big)(v^S)',
\end{aligned}
\end{equation}
in view of \eqref{eq:vs_int}$_1$, \eqref{id:thS}, and \eqref{id:qS}. Then, $(v^S,u^S,\th^S,q^S)(\x)$ gives the desired traveling wave solution to the NSCC system \eqref{eq:tx_sys}.

\subsection{Proof of Theorem~\ref{thm:ex}: Uniqueness}
Now, we prove the uniqueness of traveling wave solutions, up to translation, within the class of monotone increasing profiles connecting $v_-$ and $v_+$. Let $V=v^S$ and $W = (v^S)'$. Then, \eqref{ode_new} can be rewritten as the autonomous system
\begin{equation}\label{sys_new2}
\begin{cases}
    V' = W,\\
    W' = G(V,W),
\end{cases}    
\end{equation}
where
\[
\begin{aligned}
    G(V,W) &= \left[\frac{\kappa \mu \sigma}{RV} - \frac{\mu \tau \sigma^3}{\gamma -1} \right]^{-1} \left[\left(-\frac{\sigma^3}{\gamma -1}V(V - v_-) - \frac{\sigma^3}{2}(V - v_-)^2 + \frac{\gamma \sigma p_-}{\gamma -1}(V -v_-) \right)\right.\\
    &+\left.\left(\frac{\kappa}{R V}(p_- - 2\sigma^2 V + \sigma^2 v_-) - \frac{\mu \sigma^2}{\gamma -1} +\frac{\tau \sigma^2}{\gamma-1}\big(-\gamma p_- + (\gamma+1)\sigma^2 V- \gamma \sigma^2 v_- \big)\right)W\right].
\end{aligned}
\]
Direct computation together with \eqref{eq:RH_cond} shows that $(v_-,0)$ and $(v_+,0)$ are the only critical points of the system \eqref{sys_new2}. Moreover, by \eqref{eq:RH2} and \eqref{est:qptv},
\[
\begin{aligned}
    \det D\begin{pmatrix} W \\ G(V,W) \end{pmatrix}\Big|_{(V,W) =(v_-,0)} 
    &= \det \begin{pmatrix} 0 &1 \\ \frac{\partial G(V,W)}{\partial V} &\frac{\partial G(V,W)}{\partial W} \end{pmatrix}\Big|_{(V,W) =(v_-,0)}\\
    &= -\frac{\partial G(V,W)}{\partial V}\Big|_{(V,W)= (v_-,0)}\\
    &=- \left[\frac{\kappa \mu \sigma}{Rv_-} - \frac{\mu \tau \sigma^3}{\gamma -1} \right]^{-1}\frac{\sigma}{\gamma-1}\big(-\sigma^2 v_- + \gamma p_- \big)\\
    &= - \left[\frac{\kappa \mu \sigma}{Rv_-} - \frac{\mu \tau \sigma^3}{\gamma -1} \right]^{-1}\frac{\sigma^3(\gamma+1)}{2(\gamma-1)}(v_+ - v_-) < 0.
\end{aligned}
\]

Since the determinant of the Jacobian matrix at $(v_-,0)$ is negative, $(v_-,0)$ is a saddle point. Hence, its unstable manifold is one-dimensional. Since we consider monotone increasing profiles, any such heteroclinic orbit must lie on the same branch of the unstable manifold, and hence is unique up to translation.

\section{Quantitative Properties for Viscous Shock Waves}\label{sec:qe}
We now establish the quantitative properties of the viscous shock profiles stated in Theorem~\ref{thm:ex}, motivated by \cite{EE26}. We first prove \eqref{est:vshigh} and \eqref{est:ratio} and subsequently \eqref{est:Jac} and \eqref{est:vsexp}. Throughout this section, we fix the location of the viscous shock by $v^S(0) = \frac{v_- + v_+}{2}$.

To prove \eqref{est:vshigh}, we first note from
\eqref{sys_new}, \eqref{eq:w0inv}, and \eqref{def:vS} that
\begin{equation}\label{eq:w0eqF}
\begin{aligned}
    &(v^S)^{(n)}(\x)=\e^{n+1}w_1^{(n-1)}(z), \qquad n=1,\cdots,5,\\
    &w_0'(z)=w_1
    =A w_0(1-w_0)+\e s_1(\tau,w_0,\e)
    =\mathcal{F}(\tau,w_0,\e).
\end{aligned}
\end{equation}
The function $\mathcal{F}$ and its partial derivatives
$\partial_{w_0}^j\mathcal{F}$, $j=1,\cdots,4$, are bounded on $K$.
Since $\tau'(z)=0$ and $\e$ is constant, differentiating \eqref{eq:w0eqF}$_2$ with respect to $z$ yields
\[
\begin{aligned}
    w_1'(z) &= \partial_\tau \mathcal{F}(\tau,w_0,\e) \tau'(z) + \partial_{w_0} \mathcal{F}(\tau,w_0,\e) w_0'(z) = \partial_{w_0} \mathcal{F}(\tau,w_0,\e) w_0'(z)\\
    &=\partial_{w_0} \mathcal{F}(\tau,w_0,\e) w_1(z).
\end{aligned}
\]
Similarly, differentiating \eqref{eq:w0eqF}$_2$ up to fourth order in $z$, we obtain
\[
\begin{aligned}
    w_1''(z) &= \partial_{w_0}^2 \mathcal{F}(\tau,w_0,\e) (w_1(z))^2 +  \partial_{w_0}\mathcal{F}(\tau,w_0,\e) w_1'(z) \\
    &= \Big[\partial_{w_0}^2 \mathcal{F}(\tau,w_0,\e)\mathcal{F}(\tau,w_0,\e) + \big(\partial_{w_0}\mathcal{F}(\tau,w_0,\e)\big)^2  \Big]w_1(z),
\end{aligned}
\]
and
\[
\begin{split}
&\begin{aligned}
    w_1^{(3)}(z)=\left[\big(\partial_{w_0}^{3}\mathcal{F}\big)\mathcal{F}^2 + 4\big(\partial_{w_0}^{2}\mathcal{F}\big)\big(\partial_{w_0}\mathcal{F}\big) \mathcal{F} + \big(\partial_{w_0}\mathcal{F}\big)^3\right]w_1(z),
    \end{aligned}\\
&\begin{aligned}
    w_1^{(4)}(z) &= \left[\big(\partial_{w_0}^4 \mathcal{F}\big)\mathcal{F}^3 + 7\big(\partial_{w_0}^3 \mathcal{F}\big) \big(\partial_{w_0} \mathcal{F}\big) \mathcal{F}^2 + 4\big(\partial_{w_0}^2 \mathcal{F}\big)^2\mathcal{F}^2 + 11\big(\partial_{w_0}^2\mathcal{F}\big)\big(\partial_{w_0} \mathcal{F}\big)^2\mathcal{F} + \big(\partial_{w_0}\mathcal{F}\big)^{4}\right]w_1(z).
\end{aligned}
\end{split}
\]

Here, we have omitted the arguments \((\tau,w_0,\e)\) in the last two identities for simplicity. Using the boundness of $\mathcal{F}$ and its derivatives, we obtain


\[
|w_1^{(k)}(z)|\leq C|w_1(z)|,
\qquad k=0,\cdots,4.
\]
Consequently, for $0<\e=\delta_S\leq1$,
\begin{equation}\label{est:vsvhigh}
|(v^S)^{(n)}| \leq C\e|(v^S)'| = C\delta_S|(v^S)'|, \quad n=2,\cdots,5.
\end{equation}
Next, differentiating \eqref{eq:vsint}$_1$ and $\eqref{eq:vsint}_2$ once gives
\begin{equation}\label{est:vutheq}
  |(u^S)'|\sim|(v^S)'| \quad \text{and} \quad |(\th^S)'|\sim|(v^S)'|  
\end{equation}
respectively, for sufficiently small $\delta_S$.
Taking the second and third derivatives of \eqref{eq:vsint}$_1$ and \eqref{eq:vsint}$_2$
and using \eqref{est:vsvhigh}, we obtain
\[
\left|\big((v^S)^{(n)},(u^S)^{(n)},(\th^S)^{(n)}\big)\right|
\leq C\delta_S
\left|\big((v^S)',(u^S)',(\th^S)'\big)\right|,
\qquad n=2,3.
\]
Moreover, \eqref{eq:vsint}$_3$, together with
$|(v^S)'|\sim|(u^S)'|\sim|(\th^S)'|$,
directly implies \eqref{est:vshigh}$_1$.
Differentiating \eqref{eq:vsint}$_3$ up to three times
and using \eqref{est:vsvhigh}, we further obtain
\[
|(q^S)^{(n)}|
\leq C\delta_S
\left|\big((v^S)',(u^S)',(\th^S)'\big)\right|,
\qquad n=1,2,3.
\]
We now prove \eqref{est:ratio}. Using
$|\sigma-\sigma_-|\leq C\delta_S$ and \eqref{eq:vs}$_1$,
we obtain
\[
\left|(u^S)' + \sigma_-(v^S)'\right|
\leq C\delta_S |(v^S)'|.
\]
Next, combining \eqref{id:thS} and \eqref{est:vsvhigh}
with the estimate
\[
\left|
\frac{1}{R}(p_--2\sigma^2 v^S+\sigma^2 v_-)
+\frac{\gamma-1}{R}p_-
\right|
\leq C\delta_S,
\]
we obtain
\[
\left|(\theta^S)'
+\frac{(\gamma-1)p_-}{R}(v^S)'\right|
\leq C\delta_S |(v^S)'|.
\]
Finally, the monotonicity of $u^S$ and $\th^S$ follows directly from \eqref{eq:vs}$_1$ and \eqref{est:ratio}, respectively. 

Moreover, by \eqref{est:qptv} and the Rankine--Hugoniot condition \eqref{eq:RH_cond}, we have
\[
\frac{\tau\sigma^2R}{\gamma-1}-\frac{\kappa}{v^S}<0,
\]
and
\[
p_--\sigma^2(v^S-v_-)\ge p_- - \sigma^2 (v_+ - v_-) = p(v_+,\theta_+)>0.
\]
Combining these inequalities with $(v^S)'>0$ and $(\theta^S)'<0$,
we deduce from $\eqref{eq:vsint}_3$ that
\[
q^S = \left(\frac{\tau \sigma^2 R}{\gamma -1} - \frac{\kappa}{v^S} \right)(\th^S)' + \tau \sigma^2\big(p_-  - \sigma^2 (v^S - v_-)\big)(v^S)'>0,
\]
which proves \eqref{est:qptv0}.

Now, we prove \eqref{est:Jac} and subsequently \eqref{est:vsexp}. Since the locally invariant graph $w_1=\mathcal{F}(\tau,w_0,\e)$ contains the critical points $(\tau_1,0,0)$ and $(\tau_1,1,0)$ for every $\tau_1\in[0,M_-]$, there exists a continuous function
$\bar{s}_1(\tau,w_0,\e)$ such that
\[ s_1(\tau,w_0,\e)=w_0(1-w_0)\bar{s}_1(\tau,w_0,\e). \]
Therefore, we have
\begin{equation}\label{eq:vsreduct}
\begin{aligned}
    |(v^S)' - A(v_+ - v^S)(v^S - v_-)| &= |\e^2 w_0'(z) - A\e^2 w_0(1-w_0)| \leq \e^3 w_0(1-w_0)|\bar{s}_1(\tau,w_0,\e)|\\
    & \leq C \e^3 w_0 (1-w_0) = C\e(v_+ - v^S)(v^S - v_-),
\end{aligned}
\end{equation}
where $C>0$ is independent of $\tau\in[0,M_-]$. Since $\e=\delta_S$, this yields \eqref{est:Jac}. 

Finally, we establish the exponential decay estimates in \eqref{est:vsexp}. From \eqref{est:vutheq}, it suffices to show these estimates for $v^S$. 
Taking $\ds>0$ sufficiently small, we deduce from \eqref{est:Jac} that
\begin{equation}\label{est:v'bd}
\frac{A}{2}(v_+-v^S)(v^S-v_-)
\le (v^S)'
\le \frac{3A}{2}(v_+-v^S)(v^S-v_-).
\end{equation}
We emphasize that the coefficients in both the lower and upper
bounds in \eqref{est:v'bd} are independent of $\tau \in [0,M_-]$.

The rest of the proof is almost identical to that of \cite[Lemma 2.1]{KV21}. For completeness, we provide the details below.
Since $v^S$ is increasing and $v^S(0) = \frac{v_- + v_+}{2}$, we have 
\[
\begin{aligned}
    &\frac{v_+ - v_-}{2} = v^S(0) - v_- \leq v^S(\xi) - v_- \leq v_+ - v_-, \quad  \forall \, \xi \geq 0,\\
    &\frac{v_+ - v_-}{2} = v_+ - v^S(0) \leq v_+ - v^S(\xi) \leq v_+ - v_-, \quad \forall \, \xi \leq 0.
\end{aligned}
\]
Using the above inequalities, $|v^S - v_\pm|\leq C\delta_S$, and \eqref{est:v'bd}, we obtain
\[
\begin{aligned}
&-\frac{3A}{2}\ds(v_+-v^S(\xi)) \leq \frac{d}{d\xi}(v_+-v^S(\xi))
\le -\frac{A}{4}\ds(v_+-v^S(\xi)),
\quad \forall \, \xi\ge0,\\
&\frac{A}{4}\ds(v^S(\xi)-v_-) \leq \frac{d}{d\xi}(v^S(\xi)-v_-)
\leq \frac{3A}{2}\ds(v^S(\xi)-v_-),
\quad \forall \, \xi\le0,
\end{aligned}
\]
Integrating these inequalities and using $v^S(0) = \frac{v_- + v_+}{2}$, we obtain
\[
\begin{aligned}
&C^{-1} \ds e^{-C_2 \ds |\xi|} \leq v_+-v^S(\xi) \le C\ds e^{-C_1\ds|\xi|}, \quad \forall \, \xi\ge0,\\
&C^{-1} \ds e^{-C_2 \ds |\xi|} \leq v^S(\xi)-v_- \le C\ds e^{-C_1\ds|\xi|}, \quad \forall \,\xi\le0,
\end{aligned}
\]
for some constants $C, C_1, C_2>0$.
Substituting these estimates, together with $|v^S - v_\pm|\leq C\delta_S$, into \eqref{est:v'bd}, we finally obtain
\[
C^{-1}\ds^2e^{-C_2 \ds |\xi|} \leq (v^S)'(\xi)\le C\ds^2e^{-C_1\ds|\xi|},
\qquad \xi\in\R.
\]

\qed

\vspace{0.3cm}
\noindent \textbf{Statements and Declarations}\\

\noindent \textbf{Declaration of the use of AI:} Generative AI was used solely to assist with the final editing and proofreading of this manuscript. All results and proofs are made by the authors.\vspace{0.3cm}

\noindent \textbf{Data availability:} No datasets were generated or analyzed during the current study. \vspace{0.3cm}

\noindent \textbf{Conflict of interest:} The authors declare that they have no conflicts of interest with this work.


\bibliographystyle{acm}
	\bibliography{reference}

\end{document}